\documentclass[a4paper,12pt]{amsart}

\usepackage[margin=3cm]{geometry}
\usepackage{amssymb}
\usepackage{amsmath}
\usepackage{amsthm}
\usepackage{mathrsfs}
\usepackage{enumitem}
\setlist[enumerate,1]{label=\textup{(\arabic*)}}
\usepackage{hyperref}

\usepackage{csquotes}
\usepackage[backend=biber,style=numeric]{biblatex}
\DeclareFieldFormat{eprint:arxiv}{%
  \href{https://arxiv.org/abs/#1}{\nolinkurl{#1}}%
}

\renewbibmacro*{in:}{}

\DeclareFieldFormat
[article,inbook,incollection,inproceedings,patent,thesis,unpublished,misc]
{title}{#1}

\usepackage{tikz}
\usepackage{tikz-cd}
\usetikzlibrary{matrix,calc,arrows,decorations.pathmorphing}
\tikzset{node distance=2cm, auto}
\tikzset{cd/.style=matrix of math nodes,row sep=2em,column sep=2em, text height=1.5ex, text depth=0.5ex}
\tikzset{cdar/.style=->,auto}
\tikzset{mid/.style={anchor=mid}}
\tikzset{narrowfill/.style={inner sep=1pt, fill=white}}

\usepackage{microtype}

\theoremstyle{plain}
\newtheorem{theorem}{Theorem}[section]
\newtheorem*{theorem*}{Theorem}
\newtheorem{lemma}[theorem]{Lemma}
\newtheorem{corollary}[theorem]{Corollary}
\newtheorem{proposition}[theorem]{Proposition}
\newtheorem*{proposition*}{Proposition}

\newtheorem{introtheorem}{Theorem}
\newtheorem{introcorollary}[introtheorem]{Corollary}
\newtheorem{introprop}[introtheorem]{Proposition}

\theoremstyle{definition}
\newtheorem{definition}[theorem]{Definition}

\theoremstyle{remark}
\newtheorem{remark}[theorem]{Remark}
\newtheorem{notation}[theorem]{Notation}

\newcommand{\CC}{\mathbb{C}}
\newcommand{\ZZ}{\mathbb{Z}}
\newcommand{\Bb}{\mathcal{B}}

\newcommand{\Vv}{\mathcal{V}}
\newcommand{\eps}{\varepsilon}
\newcommand{\supp}{\operatorname{supp}}

\newcommand{\baltimes}[2]{\mathbin{_{#1}\times_{#2}}}

\newcommand{\cont}{\mathrm{C}}
\newcommand{\contc}{\cont_{\mathrm{c}}}
\newcommand{\conto}{\cont_{0}}

\newcommand{\Connes}{\mathcal{C}}

\newcommand{\lone}{\ell^1}
\newcommand{\Lone}{\mathrm{L}^1}
\newcommand{\Ltwo}{\mathrm{L}^2}
\newcommand{\Cstar}{\mathrm{C}^*}
\newcommand{\Cstarred}{\mathrm{C}^*_{\mathrm{red}}}

\newcommand{\act}{\alpha}
\newcommand{\acttwo}{\beta}
\newcommand{\actconnes}{\act^{\Connes}}
\newcommand{\actlone}{\act^{\Lone}}
\newcommand{\actcstar}{\act^{\Cstar}}

\newcommand{\rM}{\mathrm{M}}

\newcommand{\resconnes}{r^{\Connes}}
\newcommand{\reslone}{r^{\Lone}}
\newcommand{\rescstar}{r^{\Cstar}}
\newcommand{\resblank}{r}

\newcommand{\map}{\longrightarrow}

\newcommand{\Cstardash}{C$^*$-}

\title{The $\Cstar$-functor reflects actor isomorphisms}

\author{Ralf Meyer}
\address{Ralf Meyer, Mathematisches Institut, Georg-August Universität Göttingen, Bunsenstraße 3--5, 37073 Göttingen, Germany}
\email{rmeyer2@uni-goettingen.de}

\author{Sven Raum}
\address{Sven Raum, Institut für Mathematik, University of Potsdam, Campus Golm, Haus 9, Karl-Liebknecht-Str. 24--25, 14476, Germany}
\email{sven.raum@uni-potsdam.de}

\author{Jonathan Taylor}
\address{Jonathan Taylor, Institut für Mathematik, University of Potsdam, Campus Golm, Haus 9, Karl-Liebknecht-Str. 24--25, 14476, Germany}
\email{jonathan.taylor@uni-potsdam.de}

\begin{document}
\begin{abstract}
  We prove that an actor between \'etale groupoids with locally compact Hausdorff unit spaces induces an isomorphism of the maximal C*-algebras if and only if the actor arises from an isomorphism of the groupoids.
  Our major conceptual contribution making this result possible is the development of a theory for restriction maps between the maximal C*-algebras of an {\'e}tale groupoid and its full {\'e}tale subgroupoids.
  The main technical achievement establishes a localisation formula for the maximal C*-norm under restrictions to full subgroupoids. 
\end{abstract}
\maketitle

\section{Introduction}

The groupoid C$^*$-algebra construction was initially described in the 1980s by Renault \cite{Renault_GrpdApproach}, after the measure-theoretic analogue had facilitated major progress in von Neumann algebras through the work of Dye \cite{Dye1959-measure-preserving, Dye1963-measure-preserving} and Feldman--Moore \cite{FeldmanMoore1977-I, FeldmanMoore1977-II}.
Topological groupoids encompass both groups and spaces.
General locally compact groupoids naturally arise in the study of unitary representations of locally compact groups.
However, the major body of contemporary literature in the field considers {\'e}tale groupoids, which are a natural generalisation of discrete groups and allow a more favourable development of the theory.
They provide a unifying framework for the construction of C$^*$-algebras from algebraic, combinatorial, or dynamical data.
Singular foliations, topological, higher-rank, and self-similar graphs, and
left-cancellative semigroups give examples of such data, and
self-similar groups like the Grigorchuk group show that we also need
to allow non-Hausdorff {\'e}tale groupoids.
As usual, we assume the space of units to be locally compact
Hausdorff, so that the groupoid  C$^*$-algebra is defined.

On the one hand, many properties of a groupoid C$^*$-algebra may be read
off from the underlying groupoid.
For instance, there are results about amenability and nuclearity \cite{AnantharamanDelarochRenault2000, GuentnerWillettYu2017}, ideal structure \cite{KwasMeyer_EssCrossProd, KennedyKimLiRaumUrsu2021, ChristensenNeshveyev2024-isotropy-fibres, Boldrini-simplicity} and homology \cite{BonickeDellAieraGabeWillett2023}.
On the other hand, groupoid models of C$^*$-algebras can be obtained even if they are not given by construction.
Work of Spielberg \cite{Spielberg2007-models} and Li
\cite{Li_ClassifCartan} proved that every classifiable C$^*$-algebra is
the C$^*$-algebra of a twisted \'etale groupoid.
Very recently, groupoid models without a twist were found in the purely infinite setting \cite{EvingtonSibbel-diagonal} and thanks to AI-supported research the existence of untwisted groupoid models was announced also in the stably finite setting \cite{IvanovRaad-untwisted}.

With the work on the classification program shifting from the study
of single C$^*$-algebras to that of $^*$-homomorphisms between them
(see \cite{CarrionGabeSchafhauserTikuisisWhite2026,
  HuaWhite2026-uniqueness}), the development of a corresponding
groupoid perspective is strongly motivated.
Here the obvious choice of continuous functors of topological groupoids
is not suitable.
This is rooted in the fact that the group C$^*$-algebra
functor is covariant, while the functor sending a locally compact
Hausdorff space to its C$^*$-algebra of $\conto$-functions is contravariant.
One solution to this issue is to `reverse' morphisms between
topological spaces. We consider \emph{actors} between groupoids \(G\) and \(H\):
left \(G\)-actions on \(H\) which commute with the right multiplication of \(H\)
on itself. Actors and their interactions with operator algebras 
were first studied by Buneci and Stachura
\cite{BuneciStachura_morphismslocallycompactgroupoids} under a
different name.

Groupoids with actors are now established as a conceptually sound and
widely applicable framework of groupoid morphisms for which the maximal
groupoid C$^*$-algebra construction is functorial, see for instance
\cite{Tay_FunctGrpdCstarAlg}.
The actor category has been developed further from a categorical perspective,
where actors play a significant role in the work of Cockett and Garner 
\cite{CockettGarner_GeneralisingEtaleGrpds} generalising the groupoid-pseudogroup 
adjunction, showing that actors are the underlying geometric interpretation of
homomorphisms between semigroups of bisections.
Functoriality for actors is useful, for instance, to better understand the
${}^*$-homomorphisms used in \cite{BarlakLi2017-UCT, BarlakLi2020-UCT},  which
are lifted to the groupoid level by rather ad hoc constructions of
continuous functors with extra properties.
Actors also describe morphisms of graph C$^*$-algebras.
As shown in~\cite{deCastroMeyer_GraphMorphGrpdAct}, many interesting
${}^*$-homomorphisms of graph C$^*$-algebras are induced by actors between the
boundary path groupoids.

A fundamental question that arises once actors are introduced is
whether actors inducing an isomorphism between groupoid C$^*$-algebras
are invertible.  A positive answer to this question is the main
contribution of the present work.  It generalises earlier work of de
Castro and the first-named author for effective groupoids
\cite[Theorem~3.6]{deCastroMeyer_GraphMorphGrpdAct}.
This is, in turn, based on Renault's theory of Cartan
inclusions~\cite{Renault_Cartan}.
Renault shows that an effective, Hausdorff groupoid may be recovered
completely from its reduced C$^*$-algebra together with its canonical
Cartan subalgebra.

\begin{introtheorem}
  [See Theorem~\ref{thm-csntarRedReflIsos}]
  \label{introthm:iso-reflection}
  Let $G$ and~$H$ be \'etale groupoids with locally compact Hausdorff unit spaces.
  Let $\act \colon G\curvearrowright H$ be an actor.
  If~$\act$ induces an isomorphism $\actcstar_* \colon \Cstar(G) \map \Cstar(H)$, then~$\act$ is an isomorphism.
\end{introtheorem}

By means of a straightforward completion argument, we obtain similar
results for the Connes algebra as well as the $\Lone$-algebra of a
groupoid:

\begin{introcorollary}
  [See Corollary~\ref{cor-CstarandL1andConnesRefl}]
  \label{introcor:iso-reflection-connes-l1}
  Let $G$ and $H$ be \'etale groupoids with locally compact Hausdorff unit spaces. 
  If $\act \colon G\curvearrowright H$ is an actor that induces an isomorphism $\actconnes_*\colon \Connes(G) \map \Connes(H)$, $\actlone_* \colon \Lone(G) \map \Lone(H)$ or $\actcstar_* \colon \Cstar(G) \map \Cstar(H)$, then~$\act$ is an isomorphism.
\end{introcorollary}

A na\"{\i}ve variant of the question answered by Theorem~\ref{introthm:iso-reflection} asks whether groupoids giving rise to isomorphic groupoid C$^*$-algebras must be isomorphic in a natural way.
For topological spaces, Gelfand duality gives a positive answer, motivating the question as posed.
However, a group is in general not determined by its group C$^*$-algebra, as
the two finite groups of order~$4$ show.
Furthermore, blending considerations about groups and spaces, we observe that the Fourier transform induces an isomorphism $\Cstar(\ZZ) \cong \cont(\mathrm{S}^1)$.
It is however immediate to verify that the unique actor from the group $\ZZ$ to the space $\mathrm{S}^1$ is not invertible.

Let us interpret our main result in the language of category theory.
A functor $F \colon C\map D$ between categories $C$ and $D$ \emph{reflects isomorphisms} if the following condition holds: a morphism $f \colon c \map d$ in $C$ is an isomorphism if its image $Ff \colon Fc \map Fd$ is an isomorphism in~$D$.
The construction of the full groupoid \mbox{C$^*$-algebra} describes a
functor from the category of {\'e}tale groupoids with locally compact
Hausdorff space of units with actors as morphisms to the category of
\mbox{C$^*$-algebras} with nondegenerate $^*$-homomorphisms into the multiplier algebra as morphisms.
Our main Theorem~\ref{thm-csntarRedReflIsos} says exactly that this functor reflects isomorphisms.

Note that this is not the same as saying that any isomorphism $\Cstar(G)\cong \Cstar(H)$ comes from an invertible actor $\act \colon G \curvearrowright H$. 
Indeed, the examples given above show that non-isomorphic groupoids can have isomorphic C$^*$-algebras.

\subsection*{Strategy and organisation of the article}  Our starting point is a characterisation of invertible actors by a bijectivity criterion.  
The data of an actor \(\act\colon G\curvearrowright H\) provide a 
continuous \emph{anchor} map \(\rho\colon H^{(0)}\map G^{(0)}\) describing the domain
of the action.
The action map provides a family of functions
\(G_{\rho(\omega)}\map H_\omega\), \(g\mapsto g\cdot \omega\) between fibres of the 
groupoids, indexed by the units \(\omega\in H^{(0)}\).
The actor \(\act\) is \emph{fibre-bijective} if these functions are all bijections.
We refer the reader to Section~\ref{sec-grpToGrpd} for further detail on
the terminology surrounding actors.

\begin{introprop}
  [Proposition~\ref{prop-isoFibreBijAnchHomeo}]
  \label{introprop:isofibrebij}
  Let $\act \colon G\curvearrowright H$ be an actor between \'etale groupoids.
  Then $\act$ is an isomorphism if and only if it is fibre-bijective and its anchor map $\rho$ restricts to a homeomorphism $\rho|_{H^{(0)}} \colon H^{(0)} \map G^{(0)}$.
\end{introprop}

An actor that induces a surjective \mbox{$^*$-homomorphism} between
maximal groupoid C$^*$-algebras must be fibre-surjective, as we show in Lemma~\ref{lem-surjFibSurj}.

The major part of our work establishes that an actor that induces a
C$^*$-algebra isomorphism is fibre-injective and that its anchor map
defines a homeomorphism between the unit spaces.  To this end, we study restriction maps between C$^*$-algebras of a groupoid and a full subgroupoid in Section~\ref{sec-restTheory}.  In particular, we obtain the following localisation result for operator norms.
\begin{introtheorem}
  [See Theorem~\ref{thm:qVCompression}]
  \label{introthm:qvcompression}
  Let $G$ be an {\'e}tale groupoid with locally compact Hausdorff space of units.  Let $D \subseteq G^{(0)}$ be a compact subset such that the full subgroupoid $G_D^D$ is {\'e}tale.  Denote by $\resblank_D \colon \Cstar(G) \map \Cstar(G_D^D)$ the continuous extension of the restriction of functions.
  Consider the net of open sets $V \supseteq D$ ordered by reverse inclusion.
  For each such $V$ let $q_V\in \contc(G^{(0)})$ be a function with $0 \leq q_V \leq 1$, $q_V|_D \equiv 1$, and $\supp(q_V) \subseteq V$. Then
  \begin{gather*}
    \|\resblank_D(a)\|
    =
    \lim_{V \supseteq D} \|q_Vaq_V\|
    \qquad
    \text{ for all } a \in \Cstar(G).
  \end{gather*}
\end{introtheorem}

In Section~\ref{subsec-groups} we obtain the special case of
Theorem~\ref{introthm:iso-reflection} for actors from groups to
groupoids.
Here an actor is a group homomorphism to the topological full group
of the target groupoid.
In Section~\ref{sec-grpToGrpd} the general case of
Theorem~\ref{introthm:iso-reflection} is reduced to this special case
using Theorem~\ref{introthm:qvcompression}.
Section~\ref{sec-mainProof} then assembles the prepared ingredients and deduces Corollary~\ref{introcor:iso-reflection-connes-l1} from Theorem~\ref{introthm:iso-reflection}.

\subsection*{AI Declaration}

The main results and overall strategy of this article were conceived by the authors in spring and early summer 2026. A revision, streamlining the presentation and simplifying the arguments, was carried out without any use of AI in autumn 2026.  In particular, Theorem~\ref{thm:qVCompression} was proven and added to the article at this time. 
Subsequently, an AI assistant was used to proofread a draft.
Besides suggesting corrections of language and typography, it also
pointed out gaps and errors in some proofs and volunteered corrected
arguments, which we then adapted.
This concerns the proofs of Lemmas~\ref{lem-ptwiseL1UppSemCts},
\ref{lem-qVCompression-I} and~\ref{lem-fibre-surj-etale},
Theorem~\ref{thm:qVCompression} and
Corollary~\ref{cor:descent-cstar-surj}.
The main results, the overall
strategy and the original arguments are due to the authors.
All statements and proofs were checked by the authors, who take full
responsibility for the content of this article.

\subsection*{Acknowledgements}

The second author acknowledges support of the Institut Henri Poincaré (UAR 839 CNRS-Sorbonne Universit{\'e}).

\section{Notation}
\label{sec:notation}

Throughout the article, we shall use $\Gamma$ and $\Lambda$ to denote groups, and $G$ and $H$ to denote groupoids.  Their unit spaces are denoted $G^{(0)}$ and $H^{(0)}$, respectively.  The source and range maps of a groupoid are denoted by $s$ and $r$, respectively.  The letters $g,h,x,y,z$ are used for elements, and $\omega, \nu$ for units.
We assume all groupoids to be \'etale with locally compact Hausdorff unit space unless explicitly required differently.
In particular, we consider all groups as discrete groups.
We refer the reader to \cite[Part~II]{SimsSzaboWilliams_OpAlgDynGrpdCstar} for the relevant background on $\Cstar$-algebras associated to \'etale groupoids, and \cite{Tay_FunctGrpdCstarAlg}
for the handling of $\Cstar$-algebras associated to non-Hausdorff groupoids.

An open subset $U \subseteq G$ of an \'etale groupoid is a \emph{bisection} if the range and source maps are injective on $U$.
In this case, they restrict to homeomorphisms from $U$ onto the open subsets $r(U)$ and $s(U)$ of $G^{(0)}$, respectively.
We denote by $\contc(U)$ the space of functions $f\colon G \map \CC$ which are zero outside of $U$ and for which the restriction $f|_U\colon U \map \CC$ is a continuous compactly supported function.
The space $\Connes(G)$ is the linear span of all $\contc(U)$ over open bisections $U \subseteq G$ taken in the ambient vector space of all complex-valued functions on $G$.
If~$G$ is Hausdorff, a partition of unity argument shows that this space coincides with the space of continuous compactly supported functions on~$G$, but $\Connes(G)$ does not consist only of continuous functions if~$G$ is not Hausdorff.

For a subset $D\subseteq G^{(0)}$ we write
\begin{align*}
  G_D&:=s^{-1}(D)\\
  G^D&:=r^{-1}(D)\\
  G_D^D&:=G_D\cap G^D,
\end{align*}
so that $G_D^D$ is the full subgroupoid of~$G$ with object space $D$.  Note that $G_D^D$ is not necessarily {\'e}tale, even though $G$ is assumed to be so.

The space $\Connes(G)$ is equipped with a convolution product and involution given by
\begin{gather*}
  (fg)(x)
  =
  \sum_{ s(y) = r(x) } f(y^{-1}) g(yx)
  , \qquad f^*(x) = \overline{f(x^{-1})}.
\end{gather*}
It also carries the $I$-norm, which is defined as
\begin{gather*}
  \|f\|_I
  =
  \sup_{\omega\in G^{(0)}} \max \left \{ \sum_{x \in G_\omega} |f(x)| , \sum_{x\in G^\omega} |f(x)| \right \}
  .
\end{gather*}
We shall always decorate the \(I\)-norm \(\|\cdot\|_I\) with the subscript, reserving undecorated norms \(\|\cdot\|\) for \(\Cstar\)-norms.
We write $\Lone(G)$ for the completion of $\Connes(G)$ in the $I$-norm and observe that it is an algebra of functions on $G$.
The $I$-norm bounds the maximal $\Cstar$-norm on $\Connes(G)$, hence there is a unique $^*$-homomorphism $\Lone(G) \map \Cstar(G)$ extending the inclusion $\Connes(G) \subseteq \Cstar(G)$.
This ${}^*$-homomorphism is injective;
this follows from the existence of the $j$-map, which is defined in
this generality, for instance, in
\cite[Proposition~7.10]{KwasMeyer_EssCrossProd}.

\section{Restriction maps between groupoid algebras}
\label{sec-restTheory}

In this section we consider restriction maps between algebras associated with {\'e}tale groupoids and their full subgroupoids.  Let us fix standard notation.
\begin{notation}
  \label{not:etale-restriction}
  We consider a compact subset $D \subseteq G^{(0)}$ such that the subgroupoid $G_D^D$ is \'etale.
  If \(D\) is empty then \(G_D^D\) is the empty groupoid.
\end{notation}

Let us recall standard facts about the restriction map, formulated in a way that is applicable to non-Hausdorff groupoids.
We will use the language of groupoid correspondences and refer the reader to \cite{AntunesKoMeyer_BicategoryGroupoidCorr} for the necessary background.

The space $G_D$ carries a groupoid $G$-$G_D^D$-correspondence structure implemented by the groupoid composition on the left and right.
Denote by $\Connes(G_D)$ the vector space of functions on $G_D$ spanned by the subspaces $\contc(U \cap G_D)$ where $U \subseteq G$ runs through open bisections of $G$.
Then $\Connes(G_D)$ carries the structure of a $\Connes(G)$--$\Connes(G_D^D)$-bimodule and the formula
\[
  \langle f, g \rangle (x)
  =
  \sum_{y \in G_{r(x)}} \overline {f(y)} g(yx)
\]
for $f,g \in \Connes(G_D)$ and $x \in G_D^D$ defines a $\Connes(G_D^D)$-valued inner product.
We denote its completion, which is a $\Cstar(G)$-$\Cstar(G_D^D)$-correspondence, by $\Cstar(G_D)$. 

For $f \in \Connes(G)$ we denote by $f|_{G_D^D} = \resconnes_D(f)$ its
restriction, which is an element of $\Connes(G_D^D)$.  If $f \in
\Connes(G)$ and $x \in G_D^D$, then
\begin{gather*}
  \langle 1_D , f \cdot 1_D \rangle (x)
  =
  \sum_{y \in G_{r(x)}} \overline{1_D(y)} (f \cdot 1_D)(yx)
  =
  f|_{G_D^D}(x)
  .
\end{gather*}

As $a \mapsto \langle 1_D, a \cdot 1_D \rangle$ is completely positive
and contractive on $\Cstar(G)$, it follows in particular that the
restriction map $\resconnes_D\colon \Connes(G) \map \Connes(G_D^D)$
extends to a completely positive contraction $\rescstar_D \colon
\Cstar(G) \map \Cstar(G_D^D)$.  Also $\resconnes_D$ is contractive for
the $I$-norm, so that we obtain an extension $\reslone_D\colon
\Lone(G) \map \Lone(G_D^D)$.  It is the restriction of $\rescstar_D$.
If the domains and codomains are irrelevant  or clear from context, we may omit 
the superscript and denote any of the maps $\resconnes_D$, $\reslone_D$, 
or $\rescstar_D$ by $\resblank_D$.

\subsection{The image of restriction maps}
\label{sec:image-rest}

We will later need the following observation in order to reduce considerations about restrictions to functions that interact well with actors.
\begin{lemma}
  \label{lem:rest-bisection}
  Let \(V\subseteq G\) be an open bisection.
  Then \(\resconnes_D(\contc(V))=\contc(V\cap G_D^D)\).
  As a consequence, the map $\resconnes_D$ is surjective.
\end{lemma}
\begin{proof}
  Fix \(f\in\contc(V\cap G_D^D)\).
  Since \(f\) is compactly supported and \(V\cap G_D^D\subseteq V\) is closed, 
  Tietze's extension theorem provides a continuous extension \(\tilde f\in\contc(V)\).
  Hence \(\resconnes_D(\tilde f)=f\) and so \(\resconnes_D(\contc(V))=\contc(V\cap G_D^D)\).

  In order to prove surjectivity of $\resconnes_D$, consider
  \begin{gather*}
    A
    =
    \{f \in \Connes(G_D^D) \mid \exists V \subseteq G \text{ open bisection with } f \in \contc(V \cap G_D^D)\}.
  \end{gather*}
  We will show that $\Connes(G_D^D) = \operatorname{span}  A$.
  By the definition of $\Connes(G_D^D)$, it suffices to show that each subspace $\contc(U)$ for an open bisection $U \subseteq G_D^D$ lies in the linear span of~$A$.
  Fix such $U$ and fix arbitrary $f \in \contc(U)$.
  Write $K = \supp f \subseteq U$.
  Since~\(K\) is compact, there exists a finite family $(V_i)_{i =
    1}^n$ of open bisections of $G$ such that $K \subseteq \bigcup_{i
    = 1}^n V_i$.
  Write $U_i = V_i \cap U$ and let $(\varphi_i)_{i = 1}^n$ be a compactly supported continuous partition of unity on $K \subseteq U$ subordinate to $(U_i)_{i = 1}^n$.
  For each $i$, put $f_i = f \varphi_i$.
  Then, as an element of $\contc(U)$, we have $\supp (f_i) \subseteq U_i$.
  So $f_i \in \contc(U_i)$ follows.
  By construction we have $f_i \in A$.
  So $f = \sum_{i = 1}^n f_i \in \operatorname{span} A$.
\end{proof}

It will be helpful to have control over the multiplicative domain of the restriction map.  Christensen and Neshveyev in \cite[Lemma~1.4]{ChristensenNeshveyev_NonExoticCompletions} consider the case of $D$ being a singleton, that is, the restriction map $\Cstar(G)\map \Cstar(G_\omega^\omega)$ onto the isotropy group at a unit $\omega\in G^{(0)}$.  We derive an analogous result.
\begin{definition}
  \label{defn:stable-subset}
  Let $D \subseteq G^{(0)}$ be a subset.
  A subset $U\subseteq G$ is called \emph{$D$-stable} if for all $g \in U$ we have $s(g) \in D$ if and only if $r(g) \in D$.
\end{definition}

\begin{lemma}
  \label{lem-restMapMultDom}
  Let $U \subseteq G$ be an open $D$-stable subset.
  If $f \in \Connes(G)$ vanishes outside of $U$, then $f$ belongs to
  the multiplicative domain of the restriction map $\rescstar_D$.
\end{lemma}

\begin{proof}
  Let $f \in \Connes(G)$ be an element vanishing outside of $U$.
  Since~$\resblank_D$ is a completely positive contraction, the
  multiplicative domain theorem \cite[Theorem~3.1]{Choi_SchwarzIneq}
  applies and shows that it suffices to prove $\resblank_D(f^*f) =
  \resblank_D(f^*) \resblank_D(f)$ and $\resblank_D(f f^*) =
  \resblank_D(f) \resblank_D(f^*)$.

  Fix $x \in G_D^D$.  If $y \in G_{r(x)}$ satisfies $f(y) \neq 0$, then $y \in U$.
  As $s(y) = r(x) \in D$ and~$U$ is $D$-stable, it follows that $r(y) \in D$.  
  We infer that 
  \[
    \resblank_D(f^*f)(x)
    = f^*f(x)
    =
    \sum_{y\in G_{r(x)}}\overline{f(y)}f(yx)
    =
    \sum_{y\in (G_D^D)_{r(x)}}\overline{f(y)}f(yx)
    =
    \resblank_D(f^*)\resblank_D(f)(x)
    .
  \]
  
  We have shown \(\resblank_D(f^*f)=\resblank_D(f^*)\resblank_D(f)\) 
  for all \(f\in\Connes(G)\) vanishing outside a \(D\)-stable subset \(U\).
  For any such \(f\) with such \(D\)-stable subset \(U\), the adjoint \(f^*\) 
  vanishes outside of the \(D\)-stable subset \(U^{-1}\).
  Hence $\resblank_D(f f^*)=\resblank_D((f^*)^*f^*)=\resblank_D(f) \resblank_D(f^*)$ too, which finishes the proof.
\end{proof}

\subsection{The kernel of restriction maps}
\label{sec:rest-ker}

We are now going to study the kernel of restriction maps.
Our principal aim is to prove Corollary~\ref{cor:restker}, giving a precise description of the kernel of the C$^*$-restriction map.
Several intermediate results are necessary.

Let us consider the following refinement of the $I$-norm.
\begin{definition}
  \label{defn:pointwise-I-norm}
  Fix $f \in \Connes(G)$.
  For a unit $\omega\in G^{(0)}$ define the \emph{fibrewise $\lone$-seminorms}
  \begin{align*}
    N^\omega(f) & = \sum_{x\in G^\omega} |f(x)|,\\
    N_\omega(f) & = \sum_{x\in G_\omega} |f(x)|.
  \end{align*}
  We call $\|f\|_{I,\omega} = \max\{N_\omega(f),N^\omega(f)\}$ the \emph{$I$-norm at $\omega$}.
\end{definition}

\begin{lemma}
  \label{lem-ptwiseL1UppSemCts}
  For any \(f\in\Connes(G)\), unit \(\omega\in G^{(0)}\) there are 
  \begin{itemize}
  \item a finite subset $E \subseteq G^\omega$,
  \item open bisection neighbourhoods~$U_x$ of~$x$ for \(x\in E\) and
    an open neighbourhood~\(W\) of~\(\omega\),
  \item bounded functions $f_x$ for $x \in E$, which are continuous at
    least on~\(U_x\),
  \end{itemize}
  such that
  \begin{itemize}
  \item $f(y) = \sum_{x \in E} f_x(y)$ for all $y \in G$ with $r(y)
    \in W\cap \bigcap_x r(U_x)$, and
  \item $f_x(y) \neq 0$ implies $x = y$ for all $y \in G^\omega$. 
  \end{itemize}

  As a consequence, the maps \(G^{(0)}\map[0,\infty)\) given by $\nu
  \mapsto N^\nu(f)$ and $\nu \mapsto N_\nu(f)$ are upper semicontinuous.
\end{lemma}

\begin{proof}
  Write $f = \sum_{i=1}^n f_i$ for $f_i\in\contc(U_i)$ with open bisections $U_i\subseteq G$.
  As $G^{(0)}$ is locally compact and Hausdorff, if $\omega\notin r(\supp f_i)$ then we may separate \(\omega\) and \(r(\supp f_i)\) by open sets, and so \(N^\nu (f)=N^\nu(f-f_i)\) for all \(\nu\) in a neighbourhood of~\(\omega\).
  We may choose the open neighbourhood~\(W\) to be disjoint from
  \(r(\supp f_i)\) for all those~\(f_i\).
  Then we may as well discard those~\(f_i\) and assume without loss of
  generality that $\omega\in r(\supp f_i)$ for all~$i$.
  Set $E = \{x \in G^\omega \mid \exists i \colon x \in U_i\}$ and for $x$ in $E$ let $I_x = \{1 \leq i \leq n \mid x \in U_i\}$.
  Define $U_x = \bigcap_{i \in I_x} U_i$ and let~$f_x$ be the restriction
  of $\sum_{i \in I_x} f_i$ to~$U_x$.
  This satisfies $f(y) = \sum_{x \in E} f_x(y)$ for all $y \in G$ with $r(y) \in
  \bigcap_x r(U_x)$ because each~\(U_i\) is a bisection that meets~\(G^\omega\).
  The remaining properties required also follow from our construction.

  Since \(N_\nu(f)=N^\nu(f^*)\), it suffices to prove upper semicontinuity of the map
  \(\nu\mapsto N^\nu(f)\).
  We will demonstrate upper semicontinuity at the point $\omega\in G^{(0)}$.
  Since the case \(E=\emptyset\) is trivial, we may assume \(|E|\ge1\).
  Fix \(\eps>0\).
  For $x \in E$, let $V_x \subseteq U_x$ be a neighbourhood of $x$ such that $|f_x(x) - f_x(y)| < \tfrac{\varepsilon}{|E|}$ for all $y \in V_x$.
  Putting $V = W\cap \bigcap_{x \in E} r(V_x)$, we infer for all $\nu \in V$ that
  \begin{align*}
    N^\nu(f)
    & = \sum_{y\in G^\nu}|f(y)| 
    = \sum_{y\in G^\nu}\left|\sum_{x\in E}f_x(y)\right|\\
    & \leq \sum_{y\in G^\nu}\sum_{x\in E}|f_x(y)|
      = \sum_{x\in E} \sum_{y \in G^\nu \cap V_x }|f_x(y)| \\
    & < \sum_{x\in E} \left(|f_x(x)|+\frac\varepsilon{|E|}\right)\\
    & \le N^\omega(f)+\varepsilon.\qedhere
  \end{align*}
\end{proof}

Let us prove an analogue of Christensen--Neshveyev's result \cite[Lemma~2.5]{ChristensenNeshveyev_NonExoticCompletions}.
Their result provided a formula for calculating norms of restrictions from reduced groupoid C$^*$-algebras to exotic C$^*$-algebras of their isotropy groups.
In Theorem~\ref{thm:qVCompression}, we consider the maximal C$^*$-norm and restrictions to arbitrary compact subsets instead.
We prepare this by proving the $I$-norm version of our anticipated result.

\begin{lemma}
  \label{lem-qVCompression-I}
  Consider the directed set~\(\Vv\) of open sets $V \supseteq D$
  ordered by reverse inclusion.
  For each such $V$ let $q_V\in \contc(G^{(0)})$ be a function with $0 \leq q_V \leq 1$, $q_V|_D \equiv 1$, and $\supp(q_V) \subseteq V$.
  If $f \in \Lone(G)$, then
  \begin{gather*}
    \|\resblank_D(f)\|_I
    =
    \lim_{V \supseteq D} \|q_V f q_V\|_I.
  \end{gather*}
\end{lemma}

\begin{proof}
  It suffices to prove the statement for~$f$ in the dense
  subspace~$\Connes(G)$ because both sides are \(1\)-Lipschitz in the
  \(I\)-norm.
  So fix \(f\in\Connes(G)\).
  Then $\resblank_D(f) = f|_{G_D^D}$.
  The functions $f$ and~$q_Vfq_V$ agree on~$G_D^D$ because~$q_V|_D \equiv 1$.
  Hence
  \begin{gather*}
    \|f|_{G_D^D}\|_I
    =
    \|(q_Vfq_V)|_{G_D^D}\|_I
    \leq
    \|q_Vfq_V\|_I \qquad \text{ for all } V \in \Vv
    .
  \end{gather*}
  Suppose for a contradiction that there are $\varepsilon>0$ and a subnet $(V_\lambda)_\lambda$ of~$\Vv$ such that $\|f|_{G_D^D}\|_I + \varepsilon < \|q_{V_\lambda} f q_{V_\lambda}\|_I$ for all $\lambda$.
  
  Write $q_\lambda = q_{V_\lambda}$ and $C = \|f|_{G_D^D}\|_I + \varepsilon$.
  For each $\lambda$ there is $\omega_\lambda\in V_\lambda$ such that $C < \|q_{\lambda} f q_{\lambda}\|_{I,\omega_\lambda}$.
  We infer that $C < N_{\omega_\lambda} (q_{\lambda} f q_\lambda)$ or $C < N^{\omega_\lambda}(q_{\lambda}fq_\lambda)$.
  Passing to a subnet, and considering $f^*$ instead of $f$ if needed,
  we may assume that the latter inequality holds for all~$\lambda$.
  
  Write $f = \sum_{i=1}^n f_i$ for functions $f_i \in \contc(U_i)$ and open bisections $U_i\subseteq G$.
  Write $K = \bigcup_{i = 1}^n \supp f_i$, which is compact as it is a finite union of compact sets.
  As $C < N^{\omega_\lambda}(q_\lambda f q_\lambda) \leq N^{\omega_\lambda}(f)$, we find that $\omega_\lambda \in r(K)$ for all $\lambda$.
  By compactness, we may pass to a convergent subnet and assume
  without loss of generality that $\omega_\lambda \map \omega$ for
  some $\omega \in r(K)$.

  Since $\omega_\lambda \in V_\lambda$ and the $V_\lambda$ eventually lie in
  any neighbourhood of the compact set~$D$, we have $\omega \in D$.
  Let $E \subseteq G^\omega$, $U_x$ and $f_x$ for $x\in E$ be as in 
  Lemma~\ref{lem-ptwiseL1UppSemCts}.  Choose an open neighbourhood $W$
  of the finite set $s(E)\setminus D$ with $\overline{W} \cap D = \emptyset$;
  then $V_\lambda \cap W = \emptyset$ for large~$\lambda$.  For large
  $\lambda$, each $y \in G^{\omega_\lambda}$ with $f(y) \neq 0$ is the unique
  element $y_x$ of some $U_x$ with $r(y_x) = \omega_\lambda$; moreover,
  $|f_x(y_x) - f_x(x)| < \varepsilon/|E|$, and $s(y_x) \in W$ if
  $s(x) \notin D$.  Since \(r(x) = \omega \in D\) for all \(x\in E\),
  we may estimate
  \begin{multline*}
    N^{\omega_\lambda}(q_\lambda f q_\lambda)
    \le \sum_{x \in E} q_\lambda(s(y_x))\,|f_x(y_x)|
    \\< \sum_{x \in E \cap G_D^D} |f(x)| + \varepsilon
    \le N^\omega\bigl(f|_{G_D^D}\bigr) + \varepsilon
    \le \|f|_{G_D^D}\|_I + \varepsilon.
  \end{multline*}
  This contradicts the choice of~$\omega_\lambda$.
\end{proof}

Let us next prove an auxiliary result about the existence of the limits considered in Theorem~\ref{thm:qVCompression}.
\begin{lemma}
  \label{lem:qv-compression-limit-exists}
    Consider the net of open sets $V \supseteq D$ ordered by reverse inclusion.
    For each such $V$ let $q_V\in \contc(G^{(0)})$ be a function with $0 \leq q_V \leq 1$, $q_V|_D \equiv 1$, and $\supp(q_V) \subseteq V$.
    For $f \in \Lone(G)$, the limit $\lim_{V \supseteq D} \|q_V f q_V\|_{\Cstar}$ exists and does not depend on the choice of $(q_V)_V$.
  \end{lemma}
\begin{proof}
  We first show that $\lim_{V \supseteq D} \|q_V f q_V\|_{\Cstar(G)}$ exists for all $f \in \Lone(G)$.  Assuming that $r_D(f) = 0$, we infer from Lemma~\ref{lem-qVCompression-I} that
  \begin{gather*}
    \limsup_{V \supseteq D} \|q_V f q_V\|_{\Cstar}
    \leq
    \limsup_{V \supseteq D} \|q_V f q_V\|_I
    =
    0
    .
  \end{gather*}
  Hence $\lim_{V \supseteq D} \|q_V f q_V\|_{\Cstar(G)} = 0$.

  For an open neighbourhood $W \supseteq D$, we have
  \begin{gather*}
    \lim_{V \supseteq D} \|q_V f q_V - q_Vq_W f q_W q_V\|_{\Cstar(G)}
    = \lim_{V \supseteq D} \|q_V (f - q_W f q_W) q_V\|_{\Cstar(G)} = 0
  \end{gather*}
  since $r_D(f - q_W f q_W) = 0$.  Submultiplicativity of the norm thus shows that
  \begin{gather*}
    \limsup_{V \supseteq D} \|q_V f q_V\|_{\Cstar(G)}
    =
    \limsup_{V \supseteq D} \|q_V q_W f q_W q_V\|_{\Cstar(G)}
    \leq
    \|q_W f q_W\|_{\Cstar(G)}
    .
  \end{gather*}
  It follows that $\lim_{V \supseteq D} \|q_V f q_V\|$ exists.

  We now show that $\lim_{V \supseteq D} \|q_V f q_V\|$ is independent of the choice of $(q_V)_V$.
  To this end, let $(q'_V)_V$ be another net satisfying the requirements of the lemma.
  For $W \supseteq D$, we have $r_D(f - q'_W f q'_W) = 0$, which by the same argument as in the last paragraph shows that $\lim_{V \supseteq D} \|q_V f q_V\| \leq \|q'_W f q'_W\|$.
  Taking a limit over $W$ shows that $\lim_{V \supseteq D} \|q_V f q_V\| \leq \lim_{W \supseteq D} \|q'_W f q'_W\|$.
  By symmetry, we conclude the proof.
\end{proof}

The next result provides an analogue of \cite[Theorem~2.4]{ChristensenNeshveyev_NonExoticCompletions} for the maximal C$^*$-norm and for the restriction to arbitrary compact subsets, not merely isotropy groups.

\begin{theorem}
  \label{thm:qVCompression}
  Consider the net of open sets $V \supseteq D$ ordered by reverse inclusion.
  For each such $V$ let $q_V\in \contc(G^{(0)})$ be a function with $0
  \leq q_V \leq 1$, $q_V|_D \equiv 1$, and $\supp(q_V) \subseteq V$.
  Then
  \begin{gather*}
    \|\resblank_D(a)\|
    =
    \lim_{V \supseteq D} \|q_Vaq_V\|
    \qquad
    \text{ for all } a \in \Cstar(G).
  \end{gather*}
\end{theorem}

\begin{proof}
  We first consider $a \in \Lone(G)$.
  By Lemma~\ref{lem:qv-compression-limit-exists},  $\lim_{V \supseteq
    D} \|q_V a q_V\|$ exists and is independent of the choice of $(q_V)_V$.
  For $a \in \Lone(G)$ and $V \supseteq D$, the fact that the restriction map is a contractive $\conto(G^{(0)})$-bimodule map shows $\|\resblank_D(a)\|_{\Cstar(G_D^D)} = \|\resblank_D(q_V a q_V)\|_{\Cstar(G_D^D)} \leq \|q_V a q_V\|_{\Cstar(G)}$.
  Taking the limit over $V$, we find that
  \begin{gather*}
    \|\resblank_D(a)\|_{\Cstar(G_D^D)}
    \leq
    \lim_{V \supseteq D} \|q_V a q_V\|_{\Cstar(G)}
    .
  \end{gather*}

  We next show the converse inequality for self-adjoint elements $a \in \Lone(G)$.
  For such $a$ and for every $V \supseteq D$, the product $q_V a q_V$ is also self-adjoint and hence there exists a state $\varphi_V$ on $\Cstar(G)$ such that $|\varphi_V(q_V a q_V)| = \|q_V a q_V\|_{\Cstar(G)}$.
  There is a weak$^*$-convergent subnet of the contractive positive functionals $(\varphi_V(q_V \, \cdot \, q_V))_V$, say indexed by open neighbourhoods $V_\lambda \supseteq D$.
  Write $q_{V_\lambda} = q_\lambda$ and $\varphi_\lambda = \varphi_{V_\lambda}(q_\lambda \, \cdot \, q_\lambda)$.
  Furthermore, let $\varphi = \lim_\lambda \varphi_\lambda$ be the limit.
  Then
  \begin{gather*}
    |\varphi(a)|
    =
    \lim_\lambda |\varphi_\lambda(a)|
    =
    \lim_\lambda |\varphi_{V_\lambda}(q_\lambda a q_\lambda)|
    =
    \lim_\lambda \|q_\lambda a q_\lambda\|
    =
    \lim_{V \supseteq D} \|q_V a q_V\|
    .
  \end{gather*}
  If $a \in \contc(U)$ for an open subset $U \subseteq G^{(0)}
  \setminus D$, then we ultimately have $V_\lambda \cap \supp a =
  \emptyset$ and hence
  \begin{gather*}
    \varphi(a)
    =
    \lim_\lambda \varphi_\lambda(a)
    =
    \lim_\lambda \varphi_{V_\lambda}(q_\lambda a q_\lambda)
    =
    0.
  \end{gather*}
  
  We now consider the universal enveloping von Neumann algebra $\Cstar(G)^{**} \supseteq \Cstar(G)$ and identify all bounded linear functionals on $\Cstar(G)$ with their normal extensions to $\Cstar(G)^{**}$.
  By normality, we have
  \begin{gather*}
    \varphi(1_{G^{(0)} \setminus D})
    =
    \sup_{\substack{U \subseteq G^{(0)} \setminus D \text{ open}\\ f \in \contc(U), 0 \leq f \leq 1}} \varphi(f)
    =
    0
  \end{gather*}
  So $\varphi = \varphi(1_D \, \cdot \, 1_D)$.

  The assignment $f \mapsto 1_D f 1_D$ defines a map $\Lone(G) \map \Cstar(G)^{**}$.  We show that its kernel contains $\ker \reslone_D$.  We consider $\Cstar(G)^{**}$ as normally represented on a Hilbert space $\mathcal{H}$ after extending the universal representation of $\Cstar(G)$.
  For $f \in \ker \reslone_D$ and unit vectors $\xi,\eta \in \mathcal{H}$, Lemma~\ref{lem-qVCompression-I} yields
  \begin{align*}
    \lvert \langle 1_D f 1_D \xi, \eta \rangle\rvert
    & =
      \lvert \langle f 1_D \xi, 1_D \eta \rangle \rvert
      =
      \lim_{V \supseteq D}  \lvert \langle f q_V \xi, q_V \eta \rangle
    \rvert\\
    & =
      \lim_{V \supseteq D} \lvert \langle q_V f q_V \xi, \eta \rangle \rvert
      \leq
      \lim_{V \supseteq D} \| q_V f q_V\|_{\Cstar(G)} \\
    & \leq
      \lim_{V \supseteq D} \| q_V f q_V\|_{I} 
      =
    0
      .
  \end{align*}
  So $f \mapsto 1_D f 1_D$ factors through $\reslone_D\colon \Lone(G) \map \Lone(G_D^D)$.  
  Let us denote the resulting map by $\pi \colon \Lone(G_D^D) \map \Cstar(G)^{**}$.  
  It is completely positive, and for an open bisection \(U\subseteq G_D^D\), Lemma~\ref{lem:rest-bisection} shows 
  that any element of \(\contc(U)\) is the restriction of a function in 
  \(\Connes(G)\) which vanishes outside a \(D\)-stable set, so lies in the 
  multiplicative domain of restriction by Lemma~\ref{lem-restMapMultDom}.
  By the multiplicative domain theorem, it follows that 
  $\pi$ is a ${}^*$-homomorphism, hence 
  extends to a map on $\Cstar(G_D^D)$ which we still denote by $\pi$. 

  As $\varphi$ is contractive, we conclude that for self-adjoint $a \in \Lone(G)$ we have
  \begin{gather*}
    \lim_{V \supseteq D} \|q_V a q_V\|
    =
    |\varphi(a)|
    =
    |\varphi(1_D a 1_D)|
    \leq
    \|\pi(\resblank_D(a))\|
    \leq
    \|\resblank_D(a)\|
    .
  \end{gather*}
  As the converse inequality has already been proven, we infer $\lim_{V \supseteq D} \|q_V a q_V\| = \|\resblank_D(a)\|$ for all self-adjoint elements $a \in \Lone(G)$.
  Since $\Lone(G)_{\mathrm{sa}}$ is dense in $\Cstar(G)_{\mathrm{sa}}$, this implies $\lim_{V \supseteq D} \|q_V a q_V\| = \|\resblank_D(a)\|$ for all self-adjoint elements $a \in \Cstar(G)$.

  Write $R_2$ for the full equivalence relation on two elements and identify $\rM_2(\Cstar(G))$ with $\Cstar(G \times R_2)$.
  Then the results established so far show
  \begin{align*}
    \lim_{V \supseteq D} \|q_V a q_V\|
    & =
      \lim_{V \supseteq D} \left \|
      \begin{pmatrix}
        0 & q_V a q_V \\
        q_V a^* q_V & 0
      \end{pmatrix}
      \right \| \\
    & =
      \lim_{V \supseteq D} \left \|
      \begin{pmatrix}
        q_V & 0 \\ 0 & q_V
      \end{pmatrix}
      \begin{pmatrix}
        0 & a \\
        a^* & 0
      \end{pmatrix}
      \begin{pmatrix}
        q_V & 0 \\ 0 & q_V
      \end{pmatrix}
      \right \| \\
    & =
      \left \| \resblank_{D \times R_2^{(0)}}
      \begin{pmatrix}
        0 & a \\
        a^* & 0
      \end{pmatrix}
      \right \| \\
    & =
      \left \| 
      \begin{pmatrix}
        0 & \resblank_D(a) \\
        \resblank_D(a)^* & 0
      \end{pmatrix}
      \right \| \\
    & =
      \| \resblank_D(a)\|
  \end{align*}
  for arbitrary $a \in \Cstar(G)$.
\end{proof}

The norm estimates in Theorem~\ref{thm:qVCompression} allow us to describe \(\Cstar(G_D^D)\) as a Banach space quotient of \(\Cstar(G)\).

\begin{corollary}\label{cor:restQuotIso}
  The restriction map \(\resblank_D\colon \Cstar(G)\map\Cstar(G_D^D)\) induces an isometric isomorphism of Banach spaces \(\Cstar(G)/\ker(\resblank_D) \map \Cstar(G_D^D)\).
\end{corollary}

\begin{proof}
  Lemma~\ref{lem:rest-bisection} implies that \(\resblank_D\) has dense range.
  Theorem~\ref{thm:qVCompression} implies that the map induced by the
  homomorphism theorem is isometric on the quotient
  \(\Cstar(G)/\ker(\resblank_D)\)
  because \(a - q_V a q_V \in \ker(\resblank_D)\) for all~\(V\) as in
  Theorem~\ref{thm:qVCompression}.
  In particular, its image is complete and hence closed.  Hence,
  $\resblank_D$ is also surjective.
\end{proof}

\begin{remark}
  \label{rem:operator-space-quotient}
  As the restriction map $\resblank_D$ is completely positive and
  contractive, it is naturally considered as a morphism of
  (non-unital) operator systems. 
  Surjectivity follows directly from Lemma~\ref{lem-restMapMultDom} and
  the fact that the image of a C$^*$-algebra under a \({}^*\)-homomorphism
  is closed.
  The homomorphism theorem for operator spaces
  \cite[Theorem~8.7]{KennedyKimManor_NonunitalOpSys} shows that
  $\Cstar(G_D^D)$ is isomorphic to the operator system quotient of
  $\Cstar(G)$ by $\ker (\resblank_D)$.  In this context
  Corollary~\ref{cor:restQuotIso} can be equivalently phrased as
  follows: for the inclusion $\ker(\resblank_D) \subseteq \Cstar(G)$,
  the natural map from the quotient of Banach spaces
  $\Cstar(G)/\ker(\resblank_D)$ to the quotient of operator systems
  $\Cstar(G_D^D)$ is isometric.
\end{remark}

We now derive the announced description of the kernel of the \Cstardash restriction map.
\begin{corollary}
  \label{cor:restker}
  We have a dense inclusion
  \begin{gather*}
    \{\xi f + g \zeta \mid \xi, \zeta \in \conto(G^{(0)} \setminus D), f,g \in \Connes(G)\}
    \subseteq
    \ker(\rescstar_D)
  \end{gather*}
\end{corollary}

\begin{proof}
  The above inclusion holds since \(\rescstar_D\) is a $\conto(G^{(0)})$-bimodule map. 
  We prove the inclusion is dense.
  Fix $a \in \ker(\rescstar_D)$.
  Using the notation of Theorem~\ref{thm:qVCompression}, we have $0 = \lim_{V\supseteq D} q_V a q_V$ and hence
  \begin{align*}
    a
    & = \lim_{V\supseteq D} (1 - q_V + q_V) a (1 - q_V + q_V) \\
    & = \lim_{V\supseteq D} (1- q_V) a (1 - q_V) + q_V a (1 - q_V) + (1 - q_V) a q_V + q_V a q_V \\
    & = \lim_{V\supseteq D} (1 - q_V) a + q_V a (1 - q_V).
  \end{align*}
  Now fix $\varepsilon > 0$ and find $f \in \Connes(G)$ with $\|f - a\| < \tfrac{\varepsilon}{3}$ and $V \supseteq D$ such that 
  \[\|(1 - q_V) a + q_V a (1 - q_V) - a \| < \tfrac{\varepsilon}{3}.\]
  Then
  \begin{align*}
    & \|(1 - q_V) f +  q_V f (1 - q_V) - a \| \\
    \leq \,  
    & \|(1 - q_V) a +  q_V a (1 - q_V) - a \|
      +
      \|(1 - q_V) (a - f)\|
      +
      \|q_V (a - f) (1 - q_V)\| \\
    <  \, 
    & \frac{\varepsilon}{3} + \frac{\varepsilon}{3} + \frac{\varepsilon}{3} = \varepsilon .
  \end{align*}
  Since $f$ is compactly supported, there is $\eta\in\contc(G^{(0)})$ which is identically~$1$ on $r(\supp(f))\cup s(\supp(f))$.
  This ensures $\eta f=f=f\eta$.
  Set $\xi = \zeta = (1 - q_V)\eta$; both belong to $ \conto(G^{(0)} \setminus D)$.
  Set $g=q_V f$, which belongs to $\Connes(G)$.
  Then
  \begin{gather*}
    (1 - q_V) f + q_V f (1 - q_V) = \xi f + g \zeta,
  \end{gather*}
  which finishes the proof.
\end{proof}

\section{Homomorphisms into topological full groups}
\label{subsec-groups}

Recall that a bisection~\(U\subseteq H\) is a \emph{global bisection} if \(s(U)=r(U)=H^{(0)}\).
The set \([[H]]\) of global bisections is exactly the group of invertible elements of the semigroup of bisections of~$H$: the \emph{topological full group} of \(H\).
In this section we establish the analogue of our main result for a group homomorphism $\act\colon\Gamma \map [[H]]$ and the induced homomorphism $\actcstar_*\colon \Cstar(\Gamma) \map \Cstar(H)$.
For a group homomorphism $\act \colon \Gamma \map [[H]]$, the induced ${}^*$-homomorphism $\lone(\Gamma)\map \Lone(H)$ is determined by $u_g\mapsto 1_{\act(g)}$, where $u_g \in \lone(\Gamma)$ is the canonical unitary associated to $g\in\Gamma$, and $1_{\act(g)}$ is the indicator function of the global bisection $\act(g)$.
In order for \(1_{\act(g)}\) to be an element of the algebra \(\Connes(H)\), we need that the unit space \(H^{(0)}\) is compact.

We say a subset $\Lambda \subseteq [[H]]$ \emph{covers} $H$ if $H = \bigcup\Lambda$.

\begin{lemma}
  \label{lem-injCoveringGlobBis}
  Let $\Gamma$ be a group and $H$ an \'etale groupoid with compact Hausdorff unit space.
  Let $\act \colon \Gamma \map [[H]]$ be a group homomorphism and let $\actcstar_* \colon \Cstar(\Gamma) \map \Cstar(H)$ be the induced homomorphism.
  If $\actcstar_*$ is surjective, then the subgroup $\act(\Gamma) \leq [[H]]$ covers $H$.
\end{lemma}
\begin{proof}
  Let us assume that the image of $\actcstar_*$ is dense and take $h \in H$.  Let $f\in \Connes(H)$ be a function with $f(h) = 1$.  Then there is $a \in \CC[\Gamma]$ such that $\|\actcstar_*(a) - f \| < \tfrac{1}{2}$.  Note that $\actcstar_*(a) \in \Connes(H)$.  As the maximal C$^*$-norm dominates the reduced \mbox{C$^*$-norm} and thus the supremum norm on $\Connes(H)$, it follows that $|\actcstar_*(a)(h) - f(h)| < \tfrac{1}{2}$.  This shows that $\actcstar_*(a)(h) \neq 0$.  It follows that there is $g \in \Gamma$ with $h \in \act(g)$.  So $\act(\Gamma)$ covers~$H$.
\end{proof}

Let us next recall some terminology and results about traces on
groupoid algebras.  Any trace on $\Cstar(H)$ induces a probability
measure on $H^{(0)}$ by considering its restriction to the subalgebra
$\conto(H^{(0)}) \subseteq \Cstar(H)$.  The trace property ensures
that the resulting probability measure $\mu$ on $H^{(0)}$ is
\emph{$H$-invariant}, that is, for any open bisection $U \subseteq H$ we have
$\mu(s(U))=\mu(r(U))$.  See, for instance, \cite[Theorem 1.1]{Neshveyev_KMS_states}.

Given an $H$-invariant probability measure $\mu$ on $H^{(0)}$, the associated \emph{Koopman representation} $\kappa \colon \Cstar(H) \map \Bb(\Ltwo(H^{(0)},\mu))$ is the ${}^*$-homomorphism uniquely defined by the formula
\begin{equation*}
  (\kappa(f)\xi)(\omega) = \sum_{h \in H^\omega}f(h) \xi(s(h))
  \qquad
  \text{ for $\mu$-almost every } \omega \in H^{(0)},
\end{equation*}
where $f \in \Lone(H)$ and $\xi \in \Ltwo(H^{(0)}, \mu)$ are arbitrary.

\begin{theorem}
  \label{thm-grpToGrpdIsGrp}
  Let~$H$ be an \'etale groupoid with compact Hausdorff unit space,
  $\Gamma$ a discrete group, and $\act \colon \Gamma \map [[H]]$ a
  group homomorphism.
  Suppose the induced ${}^*$-homomorphism $\actcstar_* \colon
  \Cstar(\Gamma)\map \Cstar(H)$ is an isomorphism.
  Then~$H$ is a group and~$\act$ is an isomorphism of groups $\Gamma
  \map H$.
\end{theorem}

\begin{proof}
  For a point $\omega \in H^{(0)}$ denote by $q_\omega\colon [[H]] \map H_\omega$ the map sending a global bisection to the unique element with source \(\omega\).
  We will find an \(H\)-fixed point $\omega \in H^{(0)}$ such that $q_\omega \circ \act \colon \Gamma \map H_\omega$ is an isomorphism of groups and deduce afterwards that $H^{(0)} = \{\omega\}$.

  Consider the push-forward to $\Cstar(H)$ of the natural trace $\tau$ on $\Cstar(\Gamma)$.
  Its restriction to $\conto(H^{(0)})$ defines an $H$-invariant probability measure $\mu$ on $H^{(0)}$.
  Let $\kappa\colon \Cstar(H) \map \Bb(\Ltwo(H^{(0)}, \mu))$ denote the associated Koopman representation.
  For \(f\in \conto(H^{(0)})\) we denote the class of \(f\) in \(\Ltwo(H^{(0)},\mu)\) by \(\hat f\).
  As $[[H]]$ consists of global bisections, for $g \in \Gamma$, we have
  \begin{gather*}
    \kappa(\actcstar_*(u_g)) \hat 1_{H^{(0)}}
    =
    \hat 1_{r(\act(g))}
    =
    \hat 1_{H^{(0)}}
    .
  \end{gather*}
  So $\hat 1_{H^{(0)}}$ is an eigenvector for the action of
  $\overline{\operatorname{span}}\{\actcstar_*(u_g)| g\in\Gamma\} = \Cstar(H)$.
  In particular, for $f \in \conto(H^{(0)}) \subseteq \Ltwo(H^{(0)}, \mu)$ we have
  \begin{gather*}
    \hat f = \kappa(f) \hat 1_{H^{(0)}} \in \CC \hat 1_{H^{(0)}}
    .
\end{gather*}
This implies that $\mu$ is a Dirac mass, say at $\omega \in H^{(0)}$.
As $\mu$ is $H$-invariant, we infer that $\omega$ is $H$-fixed.

Let $\lambda \colon \Cstar(\Gamma) \map \Cstarred(\Gamma)$ be the natural quotient map and consider the composition $\sigma = \lambda \circ (\actcstar_*)^{-1} \colon \Cstar(H) \map \Cstarred(\Gamma)$.
As the canonical trace on $\Cstarred(\Gamma)$ is faithful, we have $\ker \lambda = \{a \in \Cstar(\Gamma) \mid \tau(a^*a) = 0\}$.
So the definition of $\mu$ implies that $\conto(H^{(0)} \setminus \{\omega\}) \subseteq \ker (\sigma)$.
By Corollary~\ref{cor:restker}, it follows that $\ker( r_\omega^{\Cstar}) \subseteq \ker (\sigma)$.
The map~\(r_\omega^{\Cstar}\) is a surjective $^*$-homomorphism
because~\(\omega\) is fixed.
Writing $\Lambda = H_\omega$, the map \(\sigma\) factors through
\(r_\omega^{\Cstar}\) and a homomorphism $\pi\colon \Cstar(\Lambda) \map \Cstarred(\Gamma)$ satisfying $\pi \circ r_\omega^{\Cstar} = \sigma$.
Write $\act^\omega = q_\omega \circ \act \colon \Gamma \map \Lambda$.
Then
\begin{gather*}
  \pi(u_{\act^\omega(g)})
  =
  \pi(u_{q_\omega \circ \act(g)})
  =
  \pi \circ r_\omega^{\Cstar} (\actcstar_*(u_g))
  =
  \lambda \circ (\actcstar_*)^{-1}(\actcstar_*(u_g))
  =
  \lambda(u_g)
  .
\end{gather*}
As $\lambda$ is injective on the group algebra of $\Gamma$, it follows that $\act^\omega$ is injective.
Furthermore, $\act(\Gamma)$ is covering $H$ by Lemma~\ref{lem-injCoveringGlobBis}, so that $\act^\omega$ is surjective.
We conclude that $\act^\omega\colon \Gamma \map \Lambda = H_\omega$ is a group isomorphism.

Using that $(\act^\omega)_*$ is an isomorphism, we find that also
\begin{gather*}
  r_\omega = (\act^\omega)^{\Cstar}_* \circ (\actcstar_*)^{-1}\colon \Cstar(H) \map \Cstar(H_\omega)
\end{gather*}
is an isomorphism.
In particular, the evaluation map at $\omega$, which is $r_\omega|_{\conto(H^{(0)})}$, is injective.
Thus $H^{(0)} = \{\omega\}$ and so \(\act=\act^\omega\colon\Gamma\map H=H_\omega\) is an isomorphism.
\end{proof}

\section{Actors and their restrictions}
\label{sec-grpToGrpd}

We start this section by recalling the definition of an actor between groupoids and how actors induce homomorphisms between C$^*$-algebras.

\begin{definition}[{\cite[Definition~4.15]{MeyerZhu_Groupoids}}]
  \label{defn-actor}
  Let $G$ and $H$ be topological groupoids.
  An \emph{actor} $\act \colon G\curvearrowright H$ consists of a continuous map $\rho \colon H \map G^{(0)}$, called the \emph{anchor}, and a continuous map $G \baltimes{s}{\rho} H \map H$, $(g,h) \mapsto g \cdot h$, called the \emph{multiplication}, satisfying
  \begin{itemize}
  \item $\rho(h) \cdot h = h$ for all $h \in H$,
  \item $r(g_1) = \rho(g_1 \cdot h)$ for all $g_1\in G$ and $h \in H$ with $s(g_1) = \rho(h)$,
  \item $(g_1 g_2) \cdot h = g_1 \cdot (g_2 \cdot h)$ for all $g_1,g_2 \in G$ and $h \in H$ with $s(g_1) = r(g_2)$ and $s(g_2) = \rho(h)$,
  \item $s(g_1 \cdot h) = s(h)$ for all $g_1 \in G$ and $h \in H$ with $s(g_1) = \rho(h)$,
  \item \(\rho(h_1 h_2) = \rho(h_1)\) and $g_1 \cdot (h_1 h_2)=(g_1\cdot h_1) h_2$ for all $g_1\in G$ and $h_1, h_2\in H$ with $s(g_1) = \rho(h_1)$ and $s(h_1) = r(h_2)$.
  \end{itemize}
  We call a pair $(g,h) \in G \times H$ \emph{$\act$-composable} if $s(g) = \rho(h)$.
  We call the actor~$\act$ \emph{proper} if the anchor map $\rho$ restricts to a proper map $\rho|_{H^{(0)}} \colon H^{(0)}\map G^{(0)}$.
\end{definition}

The first three conditions of Definition~\ref{defn-actor} describe a left action of~$G$ on $H$ as a topological space, while the final two conditions insist that this left action commutes with the canonical right action of~$H$ on itself arising from the groupoid structure of~$H$.
We recall that the anchor map $\rho \colon H \map G^{(0)}$ of an actor factors through the range map of~$H$, so it is uniquely determined by its values on the unit space of~$H$.

In \cite{MeyerZhu_Groupoids}, Zhu and the first-named author note that actors form a category and that an actor is invertible if and only if it arises from an isomorphism of topological groupoids.

Buneci and Stachura \cite{BuneciStachura_morphismslocallycompactgroupoids} showed that actors functorially induce ${}^*$-homomorphisms between maximal groupoid C$^*$-algebras of locally compact, $\sigma$-compact Hausdorff groupoids with Haar systems.
The third-named author showed in \cite{Tay_FunctGrpdCstarAlg} that their construction can be adapted to proper actors between {\'e}tale groupoids with locally compact Hausdorff space of units.
Let us recall this construction.
\begin{proposition}
  [{\cite[Section~3]{BuneciStachura_morphismslocallycompactgroupoids}, \cite[Proposition~2.8]{Tay_FunctGrpdCstarAlg}}]
  \label{prop-actToStarHom}
  Let $G$ and $H$ be {\'e}tale groupoids with locally compact Hausdorff unit space and let $\act \colon G\curvearrowright H$ be a proper actor.
  There is a ${}^*$-homomorphism $\actconnes_*\colon \Connes(G)\map \Connes(H)$ given by the formula
  \begin{equation}\label{eq-actorHomFormula}
    \actconnes_*(f)(y)
    = \sum_{\substack{x \in G_{\rho(s(y))} \\ x \cdot s(y) = y}} f(x)
    \qquad
    \text{ for all } f \in \Connes(G)
    \text{ and all } y \in H.
  \end{equation}
  The assignment $\act \mapsto \actconnes_*$ defines a functor from the category of \'etale groupoids with locally compact, Hausdorff unit space with proper actors as morphisms to the category of complex ${}^*$-algebras.
\end{proposition}

The ${}^*$-homomorphism defined in Proposition~\ref{prop-actToStarHom}
is $I$-norm contractive. It hence uniquely extends to a
${}^*$-homomorphism between the $\Lone$-algebras of the groupoids,
which we denote by $\actlone_*\colon \Lone(G) \map \Lone(H)$.
Composition with the enveloping C$^*$-algebra functor then gives a
functorial assignment $\actcstar_*\colon \Cstar(G) \map \Cstar(H)$.
If no confusion can arise, we denote all ${}^*$-homomorphisms induced
by an actor $\act$ by $\act_*$.

As our main theorem is formulated for arbitrary actors, we need the
following adaptation of Proposition~\ref{prop-actToStarHom}:

\begin{proposition}
  \label{prop:actor-functorial}
  Let $\act \colon G \curvearrowright H$ be an actor between \'etale
  groupoids with locally compact Hausdorff spaces of units.
  Then there is a unique ${}^*$-homomorphism
  $\actcstar_*\colon \Cstar(G) \map \rM(\Cstar(H))$ defined by
  $\actcstar_*(f)(\eta) = L_f(\eta)$ for all $f \in \Connes(G)$,
  $\eta \in \Connes(H)$, where
  \[
    L_f(\eta)(y)
    = \sum_{\substack{ z \in H_{s(y)}, x \in G_{\rho(z)},  \\ y = x \cdot z}} f(x)\eta(z)
  \]
  for $y \in H$.
  Furthermore, $\act$ is proper if and only if the image
  of~$\actcstar_*$ lies in $\Cstar(H)$.
\end{proposition}

\begin{proof}
  An actor $G \curvearrowright H$ is exactly a groupoid
  correspondence \(X\colon G\leftarrow H\) as
  in~\cite{AntunesKoMeyer_BicategoryGroupoidCorr} with the extra
  property that \(X=H\) with the right multiplication action on~\(H\).
  Then the construction of \(\Cstar(X)\) in
  \cite{AntunesKoMeyer_BicategoryGroupoidCorr} gives the Hilbert
  \(\Cstar(H)\)-module \(\Cstar(H)\) with the left action~\(L_f\) of
  \(\Cstar(G)\).
  This left action is a $^*$-homomorphism to the multiplier algebra
  of~\(\Cstar(H)\).
  In addition, by
  \cite[Theorem~7.14]{AntunesKoMeyer_BicategoryGroupoidCorr}, the
  left action on \(\Cstar(X)\) is by compact operators if and only if
  the correspondence~\(X\) is proper, that is, the induced map \(H^0
  \cong X/H \to G^0\) is proper.
  For actors, this says that \(L_f(\Cstar(G))\subseteq \Cstar(H)\) if and
  only if the actor is proper.
\end{proof}

\subsection{Fibrewise conditions and invertible actors}
\label{sec:fibrewise-conditions}

In this subsection, we introduce the notions of fibrewise injectivity and surjectivity of actors.
The proof of our main results establishes these properties separately and relies on a characterisation of an actor isomorphism as an actor which induces bijections between the fibres of the groupoids and for which the anchor map restricts to a homeomorphism of unit spaces.

\begin{definition}
  \label{defn-fibreMaps}
  An actor $\act \colon G\curvearrowright H$ with anchor map $\rho$ is
  \emph{fibre-injective}, \emph{fibre-surjective}, or
  \emph{fibre-bijective} if for each unit $\omega \in H^{(0)}$ the
  map
  \begin{equation}
    \label{eq:fibre_map_G_H}
    G_{\rho(\omega)} \map H_{\omega},\qquad
    g \mapsto g \cdot \omega,
  \end{equation}
  is injective, surjective, or bijective, respectively.
  We call the map \eqref{eq:fibre_map_G_H} the \emph{fibre map}.
\end{definition}

A fibre-injective actor is called `free' in \cite[Definition~2.20]{Tay_FunctGrpdCstarAlg}.
We have chosen our terminology to highlight the complementary nature of fibre-injectivity and fibre-surjectivity.
The following proposition characterises invertible actors by these notions.
It can be proved by appealing to results of \cite{MeyerZhu_Groupoids},
notably by invoking \cite[Proposition~4.21]{MeyerZhu_Groupoids} and
following the proof of \cite[Proposition~4.24]{MeyerZhu_Groupoids}.
For the reader's convenience, we give a direct proof.

\begin{proposition}
  \label{prop-isoFibreBijAnchHomeo}
  Let $\act \colon G\curvearrowright H$ be an actor between \'etale
  groupoids.
  Then~$\act$ is an isomorphism if and only if it is fibre-bijective
  and its anchor map $\rho$ restricts to a homeomorphism
  $\rho|_{H^{(0)}} \colon H^{(0)} \map G^{(0)}$.
\end{proposition}

\begin{proof}
  Assume that $\act$ is an isomorphism.  Since the assignment of the
  continuous map $\rho|_{H^{(0)}}$ to $\act$ is functorial, it follows
  that $\rho|_{H^{(0)}}$ is a homeomorphism.  Also, observe that
  sending an actor to a fibre map~\eqref{eq:fibre_map_G_H} defines a functor from the
  category of groupoids with distinguished unit to the category of
  sets.
  This implies that each fibre map is invertible, hence a bijection.

  Let us now assume that $\act$ is fibre-bijective and that $\rho|_{H^{(0)}}$ is a homeomorphism.
  The continuous map \(G\times_{s,G^0,\rho} H^{(0)} \map H\),
  \((g,\omega)\mapsto g\cdot \omega\), is also open by
  \cite[Lemma~2.5]{Tay_FunctGrpdCstarAlg}.
  This map is also bijective, hence a homeomorphism, because~\(\act\)
  is fibre-bijective.
  
  Elementary calculations show that there is an actor $\acttwo \colon H \curvearrowright G$ whose anchor map on units is $(\rho|_{H^{(0)}})^{-1} \colon G^{(0)} \map H^{(0)}$ and which satisfies $h \cdot \rho(\omega) = g$ if and only if $g \cdot \omega = h$ for all $\omega \in H^{(0)}$, $g \in G_{\rho(\omega)}$, $h \in H_\omega$.

  As compositions of actors can be calculated fibrewise, one quickly verifies $\acttwo = \act^{-1}$.
\end{proof}

We directly deduce fibre-surjectivity of actors whose induced ${}^*$-homomorphism is surjective.
\begin{lemma}
  \label{lem-surjFibSurj}
  Let $\act \colon G\curvearrowright H$ be a proper actor for which $\actcstar_*$ is surjective.
  Then $\act$ is fibre-surjective.
\end{lemma}
\begin{proof}
  As $\Connes(G) \subseteq \Cstar(G)$ is dense, its image $\actconnes_*(\Connes(G)) \subseteq \Cstar(H)$ is dense too.
  Since the maximal \Cstardash norm dominates the reduced \Cstardash
  norm and hence the supremum norm on $\Connes(H)$, it follows that
  the image of $\actconnes_*$ is dense in the supremum norm.

  Fix $\omega \in H^{(0)}$ and $h \in H_\omega$.
  Approximating an element of $\Connes(H)$ that takes the value $1$ at $h$, we find $f \in \Connes(G)$ such that $\act_*(f)(h) \neq 0$.
  Then
  \begin{gather*}
    0
    \neq
    \act_*(f)(h)
    =
    \sum_{\substack{g \in G_{\rho(\omega)} \\ g \cdot \omega = h}} f(g)
  \end{gather*}
  implies that there is some $g \in G_{\rho(\omega)}$ satisfying $g \cdot \omega = h$.
\end{proof}

The following lemma will ensure that the restricted groupoids arising through actors in subsequent sections are {\'e}tale.
\begin{lemma}
  \label{lem-fibre-surj-etale}
  Suppose $\act \colon G\curvearrowright H$ is a fibre-surjective
  actor with anchor map~$\rho$.
  Let $D \subseteq G^{(0)}$ be a closed subset and write $K = \rho^{-1}(D) \cap H^{(0)}$.
  If $G_D^D$ is {\'e}tale, then $H_K^K$ is {\'e}tale.
  In particular, $H_K^K$ is {\'e}tale if $D$ is a singleton.
\end{lemma}

\begin{proof}
  Fix $h \in H_K^K$.  As $\act$ is fibre-surjective, there is
  $g \in G_{\rho(s(h))}$ with $g \cdot s(h) = h$; then $s(g) = \rho(s(h)) \in D$
  and $r(g) = \rho(h) \in D$, so $g \in G_D^D$.  Since $G_D^D$ is \'etale,
  there is an open bisection $U \ni g$ of~$G$ such that $s(U \cap
  G_D^D)$ and $r(U \cap G_D^D)$ are open in~$D$.
  Then $U' = U \setminus s^{-1}(D \setminus s(U\cap G_D^D))
  \subseteq U$ is open and has the extra property that every $u \in U'$
  with $s(u) \in D$ lies in $G_D^D$.
  Set $V = U' \cdot H^{(0)}$; this is an open bisection of~$H$ by 
  \cite[Lemma~2.5]{Tay_FunctGrpdCstarAlg} and it contains~$h$.
  If $v = u \cdot \omega \in V$ with $\omega \in K$, then $s(u) = \rho(\omega) \in D$,
  so $r(u) \in D$ and $\rho(r(v)) = r(u) \in D$, that is, $r(v) \in K$.
  Hence $V \cap H_K^K = V \cap s^{-1}(K)$, and $s$ maps it homeomorphically
  onto the open subset $s(V) \cap K$ of~$K$.
  Thus \(s\colon H_K^K \map K\) is a local homeomorphism.
  So is \(r\colon H_K^K \map K\) because inversion is a homeomorphism
  on~\(H_K^K\).
\end{proof}

\subsection{Restricted actors and their \texorpdfstring{${}^*$}{*}-homomorphisms}
\label{subsec-restrictedActors}

In this subsection, we will introduce restrictions of actors and describe
how they interact with the restriction maps on groupoid algebras.
In view of Lemma~\ref{lem-fibre-surj-etale}, the following notion is compatible with {\'e}tale restrictions.
This will allow us to apply the restriction theory established in Section~\ref{sec-restTheory} in what follows.
\begin{notation}
  \label{not:restricted-actor}
  Let $\act \colon G \curvearrowright H$ be an actor between topological groupoids.
  Denote its anchor map by~$\rho$.
  Let $D \subseteq G^{(0)}$ be a closed subset and write $K = \rho^{-1}(D) \cap H^{(0)}$.
  Then $\act_D \colon G_D^D \curvearrowright H_K^K$ denotes the \emph{restricted actor} with anchor map $\rho|_{H_K^K}$ and multiplication given as the restriction of $G \baltimes{s}{\rho} H \map H$ to $G_D^D \baltimes{s}{\rho} H_K^K \map H_K^K$.

  In cases where \(G_D^D\) is \'etale and \(\act\) is fibre-surjective we shall 
  tacitly use that \(H_K^K\) is also \'etale by invoking Lemma~\ref{lem-fibre-surj-etale}.
  This ensures that the algebras associated to \(H_K^K\) are defined.
\end{notation}

We will be particularly concerned with restrictions of actors to
isotropy groups, which will reduce our studies to
Section~\ref{subsec-groups}.
Note that an actor $\Gamma\curvearrowright H$ where $\Gamma$ is a group defines a group homomorphism $\Gamma\map [[H]]$ via $g\mapsto g\cdot H^{(0)}$.
Conversely, any group homomorphism $\Gamma\map [[H]]$ defines an actor via left multiplication with global bisections.

The next result tells us that restriction of actors interacts nicely with restriction on C$^*$-algebras and function algebras.
\begin{proposition}
  \label{prop-restDescends}
  Let $\act \colon G \curvearrowright H$ be a proper, fibre-surjective
  actor with anchor map $\rho$ and let $D \subseteq G^{(0)}$ be a
  compact subset such that $G_D^D$ is \'etale.
  Write $K = \rho^{-1}(D) \cap H^{(0)}$.
  Then the following diagrams commute.
\[
    \begin{tikzcd}
      {\Connes(G)} & {\Connes(H)} \\
      {\Connes(G_D^D)} & {\Connes(H_K^K)}
      \arrow["{\actconnes_*}", from=1-1, to=1-2]
      \arrow["{\resconnes_D}"', from=1-1, to=2-1]
      \arrow["{\resconnes_K}", from=1-2, to=2-2]
      \arrow["{(\act_D)^{\Connes}_*}"', from=2-1, to=2-2]
    \end{tikzcd}
    \quad
    \begin{tikzcd}
      {\Lone(G)} & {\Lone(H)} \\
      {\Lone(G_D^D)} & {\Lone(H_K^K)}
      \arrow["{\actlone_*}", from=1-1, to=1-2]
      \arrow["{\reslone_D}"', from=1-1, to=2-1]
      \arrow["{\reslone_K}", from=1-2, to=2-2]
      \arrow["{(\act_D)^{\Lone}_*}"', from=2-1, to=2-2]
    \end{tikzcd}
    \quad
    \begin{tikzcd}
      {\Cstar(G)} & {\Cstar(H)} \\
      {\Cstar(G_D^D)} & {\Cstar(H_K^K)}
      \arrow["{\actcstar_*}", from=1-1, to=1-2]
      \arrow["{\rescstar_D}"', from=1-1, to=2-1]
      \arrow["{\rescstar_K}", from=1-2, to=2-2]
      \arrow["{(\act_D)^{\Cstar}_*}"', from=2-1, to=2-2]
    \end{tikzcd}
\]
\end{proposition}
\begin{proof}
  By density, all considerations reduce to showing that the leftmost diagram for \(\actconnes_*\colon \Connes(G)\map \Connes(H)\) commutes.
  The proof proceeds by calculating and evaluating both compositions from $\Connes(G)$ to $\Connes(H_K^K)$.
  Pick $h \in H_K^K$ and $g \in G_{\rho(s(h))}$ satisfying $g \cdot s(h) = h$.
  Then $s(g) = \rho(s(h)) \in D$ and $r(g) = \rho(g \cdot s(h)) = \rho(h) \in D$.
  We now calculate for arbitrary $f\in \Connes(G)$ and $h \in H_K^K$:
  \begin{gather*}
    \resblank_K(\act_*(f))(h)
    = \act_*(f)(h)
    = \sum_{\substack{g \in G_{\rho(s(h))} \\ g \cdot s(h) = h}} f(g)
    = \sum_{\substack{ g \in (G_D^D)_{\rho(s(h))} \\ g \cdot s(h) = h}}f(g)
     = (\act_D)_*(\resblank_D(f))(h)
      .
  \end{gather*}
  This completes the proof.
\end{proof}

We can now draw an immediate conclusion about descent of surjectivity of homomorphisms induced by actors.

\begin{corollary}
  \label{cor:descent-cstar-surj}
  Let $\act \colon G \curvearrowright H$ be a proper
  actor and $D \subseteq G^{(0)}$ be a compact subset such
  that~$G_D^D$ is \'etale.
  Write $K = \rho^{-1}(D) \cap H^{(0)}$.
  If~$\actcstar_*$ is surjective then $(\act_D)^{\Cstar}_*$  is surjective.
\end{corollary}

\begin{proof}
  Combining Lemmas~\ref{lem-surjFibSurj} and \ref{lem-fibre-surj-etale} 
  shows that \(H_K^K\) is \'etale and the homomorphism \((\act_D)^{\Cstar}_*\) is defined.
  Since $(\act_D)^{\Cstar}_*$ is a ${}^*$-homomorphism between
  \Cstardash algebras, it suffices to show that its range is dense.
  Since~$\actcstar_*$ is surjective,
  Proposition~\ref{prop-restDescends} shows that the image of
  $(\act_D)^{\Cstar}_*$ contains the image of~\(\rescstar_K\),
  which contains the image of~\(\resconnes_K\).
  But the image of~\(\resconnes_K\) is \(\Connes(H_K^K)\) by
  Lemma~\ref{lem:rest-bisection}, which is dense in \(\Cstar(H_K^K)\).
\end{proof}

We are ready to show that a proper actor inducing an isomorphism of
maximal groupoid C$^*$-algebras induces isomorphisms of the isotropy
group C$^*$-algebras via restriction.

\begin{theorem}
  \label{thm:restriction-isomorphism}
  Let $\act \colon G \curvearrowright H$ be a proper actor and let $\omega \in G^{(0)}$ be a unit.
  Write $K = \rho^{-1}(\omega) \cap H^{(0)}$.
  If $\actcstar_*$ is an isomorphism then $(\act_\omega)^{\Cstar}_*$
  is an isomorphism.
\end{theorem}

\begin{proof}
  Lemma~\ref{lem-surjFibSurj} and
  Lemma~\ref{lem-fibre-surj-etale} show that~\(\act\) is
  fibre-surjective and that~\(H_K^K\) is \'etale.
  Write $\Gamma = G_\omega^{\omega}$.
  We consider the completely positive contraction
  \begin{gather*}
    \Psi = \rescstar_\omega \circ (\actcstar_*)^{-1} \colon \Cstar(H)
    \xrightarrow{(\actcstar_*)^{-1}} \Cstar(G)
    \xrightarrow{\rescstar_\omega} \Cstar(\Gamma).
  \end{gather*}
  We claim that $\ker \Psi$ contains $\ker \rescstar_K$.
  Then~$\Psi$ will descend to a map from $\Cstar(H_K^K)$ to $\Cstar(\Gamma)$.
  We will afterwards prove that this is an inverse of $(\act_\omega)^{\Cstar}_*$.

  We claim that $\conto(H^{(0)} \setminus K) \subseteq \ker \Psi$.
  Indeed, since $\act_*(\conto(G^{(0)} \setminus \{\omega\}))$
  generates $\conto(H^{(0)} \setminus K)$ as an ideal of
  $\conto(H^{(0)})$, the Cohen--Hewitt Factorisation Theorem implies
  that every element of $\conto(H^{(0)} \setminus K)$ is of the form
  $a = \act_*(a_1) a_2$ for $a_1 \in \conto(G^{(0)} \setminus
  \{\omega\})$ and $a_2\in \conto(H^{(0)})$.
  We calculate
  \begin{gather*}
    \Psi(a)
    =
    \Psi(\act_*(a_1) a_2)
    =
    r_\omega( a_1 (\actcstar_*)^{-1}(a_2))
    =
    r_\omega( a_1) r_\omega( (\actcstar_*)^{-1}(a_2))
    =
    0.
  \end{gather*}
  By Corollary~\ref{cor:restker} elements of the form $af + gb$ for
  $a,b\in \conto(H^{(0)} \setminus K)$ and $f,g \in \Connes(H)$ are
  dense in the kernel of $\rescstar_K$.  Since $\ker \Psi$ is
  self-adjoint and closed, it suffices to consider elements of the
  form $af$.  Now the Kadison--Schwarz inequality implies
  \begin{gather*}
    \Psi(af)\Psi(af)^*
    \leq
    \Psi(aff^*a^*)
    \leq
    \|f\|^2 \Psi(aa^*)
    =
    0
    .
  \end{gather*}
  We have shown that $\ker \rescstar_K \subseteq \ker \Psi$.
  The induced map
  \(\Cstar(H)/\ker \rescstar_K \map \Cstar(H_K^K)\) is an isomorphism
  of Banach spaces by Corollary~\ref{cor:restQuotIso},
  so~\(\Psi\) descends to a map $\psi \colon \Cstar(H_K^K) \map
  \Cstar(\Gamma)$ with $\psi \circ \rescstar_K = \Psi$.

  Next, we compute that $\psi \circ (\act_\omega)^{\Cstar}_* \circ
  \rescstar_\omega = \rescstar_\omega$, using that restriction and actor
  maps are compatible as in Proposition~\ref{prop-restDescends} and the
  definitions of $\psi$ and~$\Psi$:
  \begin{gather*}
    \psi \circ (\act_\omega)^{\Cstar}_* \circ \rescstar_\omega (a)
    = \psi \circ \rescstar_K \circ \actcstar_*(a)
    = \Psi \circ \actcstar_*(a)
    = \rescstar_\omega(a),
  \end{gather*}
  for all $a \in \Cstar(G)$.  
  Since~$\rescstar_\omega$ has dense range by
  Lemma~\ref{lem:rest-bisection}, this implies that
  $\psi \circ (\act_\omega)^{\Cstar}_*$ is the identity map.
  Since $(\act_\omega)^{\Cstar}_*$ is surjective by
  Corollary~\ref{cor:descent-cstar-surj}, it then follows that~$\psi$
  is a homomorphism and inverse to $(\act_\omega)^{\Cstar}_*$.
\end{proof}

\section{The main theorem and consequences}
\label{sec-mainProof}

We are almost ready to prove our main results, which 
combine and apply the machinery we have established 
up to this point.
We require one more technical tool.

\begin{lemma}
  \label{lem:fibreInjective}
  Let $\act \colon G \curvearrowright H$ be a proper actor such that the
  induced \mbox{${}^*$-homomorphism} $\actcstar_* \colon \Cstar(G) \map
  \Cstar(H)$ is an isomorphism.
  Then~$\act$ is fibre-injective and its anchor map restricts to a
  bijection \(H^{(0)} \map G^{(0)}\).
\end{lemma}

\begin{proof}
  Fix $\omega\in G^{(0)}$ and set $K = \rho^{-1}(\omega) \cap
  H^{(0)}$.
  Then $(\act_\omega)^{\Cstar}_* \colon \Cstar(G_\omega^\omega) \map
  \Cstar(H_K^K)$ is an isomorphism by
  Theorem~\ref{thm:restriction-isomorphism}.
  Thus \(K\neq\emptyset\).
  Since~$G_\omega^\omega$
  is a group, Theorem~\ref{thm-grpToGrpdIsGrp} applies and shows that
  $K = \{\nu\}$ is a singleton.
  As~$\omega$ is arbitrary, $\rho|_{H^{(0)}}$ is bijective.

  Theorem~\ref{thm-grpToGrpdIsGrp} also says that $\act_\omega \colon
  G_\omega^\omega \map H_\nu^\nu$ is an isomorphism of groups.  Let
  $g_1, g_2 \in G_\omega$ satisfy $g_1 \cdot \nu = g_2 \cdot \nu$.
  Then \(r(g_1) = \rho(g_1 \cdot \nu) = \rho(g_2\cdot \nu) = r(g_2)\),
  so that $g_1^{-1} g_2$ is defined.
  Clearly,
  $g_1^{-1} g_2\in G_\omega^\omega$ and $g_1^{-1} g_2 \cdot \nu =
  \nu$.
  Hence $g_1^{-1} g_2 = \omega$, which implies $g_1 = g_2$.
  As~$\omega$ was arbitrary, this shows that~$\act$ is fibre-injective.
\end{proof}

Let us now prove our main result.
\begin{theorem}
  \label{thm-csntarRedReflIsos}
  Let $\act \colon G\curvearrowright H$ be an actor.
  If~$\actcstar_*$ is an isomorphism, then~$\act$ is an isomorphism.
\end{theorem}
\begin{proof}
  Proposition~\ref{prop:actor-functorial} shows that the actor~$\act$
  is proper and Lemma~\ref{lem-surjFibSurj} shows that~$\act$ is
  fibre-surjective.
  By Lemma~\ref{lem:fibreInjective}, it is fibre-injective and its
  anchor map restricts to a continuous proper bijection \(H^{(0)} \map
  G^{(0)}\), hence is a homeomorphism.
  Appealing to Proposition~\ref{prop-isoFibreBijAnchHomeo} we conclude that $\act$ is an isomorphism.
\end{proof}

The result for C$^*$-algebras we established immediately implies suitable analogues for the \(\Connes\)-algebras and the $\Lone$-algebras.
For an ample groupoid~\(G\) (that is, an \'etale groupoid with totally 
disconnected unit space), Clark and Zimmerman 
\cite{ClarkZimmerman_SteinbergAlgEtaleGrpdCstar} show that the complex 
Steinberg algebra has \(\Cstar(G)\) as its enveloping C$^*$-algebra, 
yielding an analogous result for Steinberg algebras
(see, for example, \cite{Steinberg_GrpdInvSemigrpAlg} for the notion of
Steinberg algebra).
Clark and Zimmerman show that any representation of the Steinberg algebra
\(A(G)\) extends to the Connes algebra \(\Connes(G)\), and when \(G\) is
second-countable, this representation is bounded in the \(I\)-norm.
Neshveyev \cite[Proposition~3.1]{Neshveyev_Disintegration} shows that
second-countability may be waived; all representations of \(\Connes(G)\) 
are \(I\)-norm bounded for any étale groupoid \(G\) with locally compact 
Hausdorff unit space.

\begin{corollary}
  \label{cor-CstarandL1andConnesRefl}
  If $\act \colon G\curvearrowright H$ is an actor that induces an isomorphism $\actconnes_*\colon \Connes(G) \map \Connes(H)$, $\actlone_* \colon \Lone(G) \map \Lone(H)$ or $\actcstar_* \colon \Cstar(G) \map \Cstar(H)$, then~$\act$ is an isomorphism.  This also happens if \(G\) and~\(H\) are ample and $\alpha$ induces an isomorphism \(A(G)\map A(H)\) between the complex Steinberg algebras.
\end{corollary}

\begin{proof}
  We have not yet discussed how a non-proper actor induces a
  homomorphism from \(\Connes(G)\), \(\Lone(G)\), and \(A(G)\) to the
  multiplier algebras of \(\Connes(H)\), \(\Lone(H)\) and \(A(H)\),
  respectively.
  We leave out this discussion because once the formula for~\(L_f\) in
  Proposition~\ref{prop:actor-functorial} induces a map from
  \(\Connes(G)\), \(\Lone(G)\), or \(A(G)\) to \(\Cstar(H)\), the
  actor has to be proper by Proposition~\ref{prop:actor-functorial}
  because these subspaces are dense in \(\Cstar(G)\).
  Therefore, only a proper actor may induce an isomorphism
  \(\Connes(G)\cong \Connes(H)\), \(\Lone(G)\cong \Lone(H)\), or
  \(A(G) \cong A(H)\).

  As the enveloping C$^*$-algebra is functorial, each condition implies that $\actcstar_*$ is an isomorphism, and \cite[Theorem~7.1]{ClarkZimmerman_SteinbergAlgEtaleGrpdCstar} implies that an isomorphism of Steinberg algebras yields an isomorphism of groupoid C$^*$-algebras in the ample case. 
  So Theorem~\ref{thm-csntarRedReflIsos} applies.
\end{proof}

\printbibliography
\end{document}